\documentclass[11pt,a4paper]{article}
\usepackage[margin=26mm]{geometry}
\usepackage{amsmath,amssymb,amsthm}
\usepackage[unicode,hidelinks]{hyperref}
\usepackage{booktabs}
\usepackage{xcolor}
\newtheorem{theorem}{Theorem}[section]
\newtheorem{proposition}[theorem]{Proposition}
\newtheorem{lemma}[theorem]{Lemma}
\newtheorem{corollary}[theorem]{Corollary}
\theoremstyle{definition}
\newtheorem{definition}[theorem]{Definition}
\newtheorem{example}[theorem]{Example}
\theoremstyle{remark}
\newtheorem{remark}[theorem]{Remark}
\newcommand{\C}{\mathbb C}
\newcommand{\Z}{\mathbb Z}
\newcommand{\Id}{\mathrm{id}}
\newcommand{\End}{\operatorname{End}}
\newcommand{\ad}{\operatorname{ad}}

\title{Local and $2$-Local Rota--Baxter and Anti-Rota--Baxter\\
Operators on Witt and Virasoro Algebras}
\author{Sania Asif$^{1}$ \quad and \quad Bakhtiyor~Yusupov$^{2,3}$\\[0.7em]
\small $^{1}$Institute of Mathematics, Henan Academy of Sciences,  NO.228, Chongshi Village,\\ \small Zhengdong New District, Zhengzhou, Henan 450046, P. R. China.\\
\small \href{mailto:11835037@zju.edu.cn}{\texttt{11835037@zju.edu.cn}}\\[0.45em]
\small $^{2}$V. I. Romanovskiy Institute of Mathematics, Uzbekistan Academy of Sciences,\\
\small Tashkent 100174, Uzbekistan.\\
\small $^{3}$Department of Applied Mathematics and Mathematical Physics,\\
Urgench State University,\\
\small Urgench, Uzbekistan.\\
\small \href{mailto:baxtiyor_yusupov_93@mail.ru}{\texttt{baxtiyor\_yusupov\_93@mail.ru}}}
\date{}
\begin{document}
\maketitle

\begin{abstract}
We investigate local and $2$-local Rota--Baxter and anti-Rota--Baxter operators on the complex Witt and Virasoro algebras. The central question is whether pointwise or two-point interpolation conditions force a map to satisfy the corresponding weight-$\lambda$ Rota--Baxter or weight-zero anti-Rota--Baxter identities. At weight zero, we prove that every linear $2$-local map of rank at most one automatically satisfies both defining identities. In contrast, we construct a proper linear $2$-local map of rank two on the Virasoro algebra, establishing that rank two is the minimal rank for such counterexamples. Both algebras also admit nonlinear $2$-local maps. At nonzero weight, we classify all ordinary rank-one operators via Laurent polynomial evaluations. This classification yields rigidity for linear $2$-local maps with rank-one witnesses, and for maps with image in $\C L_0$ even when witnesses are unrestricted. By combining evaluation operators with projections from direct sum decompositions, we construct nonlinear $2$-local maps at every nonzero weight. Furthermore, we show that linear $2$-local maps with homogeneous witnesses satisfy the defining identities on both algebras, regardless of whether the witness degree varies with the pair. We provide a complete classification of $2$-local maps with degree-zero witnesses on the Virasoro algebra and establish a necessary and sufficient lifting criterion for central extensions. This criterion explicitly identifies a nonliftable ordinary operator and clarifies the interpolation constraints for local and $2$-local maps.
\end{abstract}



\section{Introduction}

Rota--Baxter operators, originating from Baxter's foundational identity \cite{Baxter}, have become fundamental tools across algebra and mathematical physics. They have attracted considerable attention due to their connections with compatible algebraic structures, the classical Yang--Baxter equation \cite{Bai,Semenov}, and the construction of new Lie algebra structures, including post-Lie algebras and generalized Lax pairs \cite{BaiGuoNi,BurdeGubarev}. Given a Lie algebra $\mathfrak g$ and a scalar $\lambda\in\mathbb C$, a linear operator $R\colon\mathfrak g\to\mathfrak g$ is called a Rota--Baxter operator of weight $\lambda$ if
\begin{equation}\label{eq:intro-rb}
[R(x),R(y)]
=
R\bigl([R(x),y]+[x,R(y)]+\lambda[x,y]\bigr),
\qquad x,y\in\mathfrak g.
\end{equation}
The Rota--Baxter operator of weight zero plays an important role in the study of compatible Lie algebra structures. Alongside this, the anti-Rota--Baxter identity of weight zero is given by
\begin{equation}\label{eq:intro-antirb}
[R(x),R(y)]
=
-R\bigl([R(x),y]+[x,R(y)]\bigr).
\end{equation}
This identity arises from anti-$\mathcal O$-operators for the adjoint representation \cite{LiuBai}, with homogeneous solutions on Witt and Virasoro algebras studied by Azizov \cite{Azizov}, dimension-three classifications appearing in \cite{AzizovKh}, and related homogeneous classifications on Witt-type Lie superalgebras investigated in \cite{Amor,BenAbdallah}.

These operator identities also extend to the conformal algebra setting. Rota--Baxter and Nijenhuis operators on Hom-associative conformal algebras and their Loday-type extensions have been investigated \cite{AsifWangRB,AsifWangBiHom}, alongside cohomology and deformation theory for twisted operators \cite{AsifYuanWang}. For Lie conformal algebras, classifications on the current algebra of $\mathfrak{sl}_2$ \cite{GubarevKozlov} and twisting constructions for relative operators \cite{YuanLiu} provide further context.

The definitions of local and $2$-local operators used here follow the interpolation viewpoint of Kadison \cite{Kadison} and \v{S}emrl \cite{Semrl}. In the Lie algebra setting, local and $2$-local derivations have been extensively investigated on finite-dimensional Lie algebras \cite{AKLocal,AKR}, classical locally simple Lie algebras \cite{AKYLocally}, and through related notions of local and $2$-local $1/2$-derivations \cite{KhYHalf}. For infinite-dimensional algebras, results on generalized Witt algebras, the classical Witt algebra, and the Virasoro algebra appear in \cite{AKYWitt,AYVirasoro,AYInfinite,YusupovWitt}, with local derivations on Witt algebras and local mappings on super-Virasoro algebras treated in \cite{ChenZhaoZhao,WuGao}.

One of the important questions is to explore whether the Rota--Baxter and anti-Rota--Baxter identities are preserved under local and $2$-local interpolation. Let $\mathcal S$ be a prescribed class of linear operators on a Lie algebra $\mathfrak g$. A linear map $T\colon\mathfrak g\to\mathfrak g$ is called \emph{local} with witnesses in $\mathcal S$ if, for every $x\in\mathfrak g$, there exists $R_x\in\mathcal S$ such that $T(x)=R_x(x)$. A map $\Delta\colon\mathfrak g\to\mathfrak g$ is called \emph{$2$-local} with witnesses in $\mathcal S$ if, for every pair $x,y\in\mathfrak g$, there exists a single operator $R_{x,y}\in\mathcal S$ such that
\[
\Delta(x)=R_{x,y}(x),\qquad
\Delta(y)=R_{x,y}(y).
\]
Unlike local maps, $2$-local maps are not assumed to be linear. The main problem is to determine whether these pointwise and two-point conditions force the resulting map to satisfy the corresponding identity. When a local or $2$-local map fails to satisfy the identity, we investigate the possible forms of such maps and examine how their properties depend on the choice of witnesses and the structure of the underlying Lie algebra.

We study these questions for the Witt algebra $W$ and the Virasoro algebra $V$. Both algebras are $\mathbb Z$-graded with one-dimensional homogeneous components, except for the degree-zero component of $V$, which is two-dimensional and contains the central element. The Virasoro algebra is the universal central extension of the Witt algebra. Unlike the Witt algebra, its bracket contains an additional central term:
\[
[L_m, L_n]=(m-n)L_{m+n}+\delta_{m+n,0}\frac{m^3-m}{12}C.
\]
This term contributes to the Rota--Baxter identities when the indices sum to zero and introduces additional conditions on the operators. The grading allows us to study the action of operators on individual homogeneous components, while the central extension provides a way to compare the corresponding results for $W$ and $V$. Existing classifications of Rota--Baxter and anti-Rota--Baxter operators on these algebras, particularly those concerning homogeneous operators, are highly relevant to our work \cite{Azizov,Gao}.

We begin with rank-one operators at weight zero. We give a necessary and sufficient condition for an operator of the form $R_\varphi(x)=\varphi(x)v$ to satisfy both the Rota--Baxter and anti-Rota--Baxter identities. Using this condition, we prove that every linear map of rank at most one that is $2$-local for either identity, with arbitrary witnesses, satisfies both identities. We then consider linear maps with images contained in $\mathbb C L_0$ for the Witt algebra or $\mathbb C L_0\oplus\mathbb C C$ for the Virasoro algebra. Every linear map with image contained in $\mathbb C L_0$ is local, and such a map is $2$-local if and only if its defining functional vanishes on all but at most one homogeneous component. We also classify linear $2$-local maps with images contained in $\mathbb C L_0\oplus\mathbb C C$. Finally, using scalar-homogeneous functions on quotient spaces, we construct nonlinear $2$-local Rota--Baxter and anti-Rota--Baxter maps.

For nonzero weights, we classify Rota--Baxter operators with images contained in $\mathbb C L_0$. Apart from the zero operator, these operators are determined by evaluations of Laurent polynomials at nonzero complex numbers. Using this classification, we describe local and $2$-local maps whose witnesses belong to this family of evaluation operators. In particular, we show that there exist local Rota--Baxter maps that are not $2$-local. We also prove the existence of nonlinear $2$-local Rota--Baxter maps for every nonzero weight by using evaluation operators and projections arising from direct sum decompositions of the Lie algebra into Lie subalgebras. We further consider rank-one Rota--Baxter operators without restricting their images. We first describe the codimension-one Lie subalgebras of the Witt and Virasoro algebras using evaluation functionals. While subalgebras of finite codimension in the Witt algebra have been analyzed in \cite{Buzaglo}, we specifically utilize the classification of codimension-one subalgebras by Ondrus and Wiesner \cite{OndrusWiesner} to classify all nonzero rank-one Rota--Baxter operators of nonzero weight. We then prove that every linear $2$-local map with witnesses of rank at most one is an ordinary Rota--Baxter operator of rank at most one. This result remains valid even when the image lines of the witnesses vary with the pair of elements. We also show that linear $2$-local maps with images contained in $\mathbb C L_0$ satisfy the Rota--Baxter identity without any restriction on their witnesses.

We further investigate the role of the grading in the study of local and $2$-local maps. For the Witt algebra, we prove that every local or $2$-local map with witnesses of a fixed degree is itself a homogeneous operator satisfying the corresponding identity. We also show that every nonzero homogeneous Rota--Baxter operator of nonzero weight on either $W$ or $V$ has degree zero. For the Virasoro algebra, we classify local and $2$-local maps with degree-zero witnesses in terms of their values on the degree-zero component and their profiles on the remaining homogeneous components. These classifications cover the weight-zero Rota--Baxter identity, the anti-Rota--Baxter identity, and the Rota--Baxter identity of nonzero weight. Finally, we prove that every linear $2$-local map on $W$ or $V$ with homogeneous witnesses is itself a homogeneous operator satisfying the corresponding identity, even when the degree of the witness depends on the chosen pair.

We study the relationship between Rota--Baxter operators on the Witt and Virasoro algebras through the central extension of $W$. We establish a lifting criterion that determines when a Rota--Baxter operator on $W$ extends to a center-preserving operator on $V$. The criterion involves the central $2$-cocycle and certain alternating maps associated with the operator. We also give an example of a weight-zero Rota--Baxter operator on $W$ that does not admit a center-preserving lift to $V$. In addition, we establish descent and interpolation results for local and $2$-local maps. We show that rank-one operators and certain local constructions admit lifts to $V$ that annihilate the center. These results describe how the central extension affects the existence and properties of Rota--Baxter operators on the two algebras.

The paper is organized as follows. Section~2 introduces the notation and basic definitions and studies rank-one operators and local and $2$-local maps at weight zero. Section~3 is devoted to evaluation operators at nonzero weight, including their classification, nonlinear two-point interpolation, rank-one operators with arbitrary image, and linear two-point interpolation with unrestricted witnesses. Section~4 investigates homogeneous and degree-zero witnesses, with particular attention to prescribed-degree witnesses on the Witt algebra, degree-zero witnesses on the Virasoro algebra, and linear maps with homogeneous witnesses. Section~5 concerns central extensions and linear $2$-local counterexamples, including descent and lifting results, a minimal-rank counterexample, and restrictions on higher-rank linear $2$-local maps. Section~6 presents concluding remarks and several classification problems that remain open.

All vector spaces and algebras considered in this paper are over $\mathbb C$. The Witt and Virasoro algebras are denoted by $W$ and $V$, respectively, where $L_n$ for $n\in\mathbb Z$ denotes their standard basis element and $C$ is the central charge in $V$. Both algebras carry their standard $\mathbb Z$-gradings. For $\mathfrak g=W$ or $V$, the homogeneous component of degree $n$ is denoted by $\mathfrak g_n$, and its dual space by $\mathfrak g^*$. The parameter $\lambda\in\mathbb C$ denotes the weight of a Rota--Baxter operator. Throughout, $\mathcal S$ stands for a prescribed class of linear operators serving as witnesses for local and $2$-local maps.
\section{Preliminaries and Weight-Zero Rota--Baxter Operators}
For a linear operator $R$ on a Lie algebra $\mathfrak g$, let
\[
B_R(x,y)=[R(x),y]+[x,R(y)].
\]
The Rota--Baxter opertaor of weight $\lambda\in\C$ and the
anti-Rota--Baxter operator of weight $0$ are, respectively,
\begin{align}
[R(x),R(y)]&=R\bigl(B_R(x,y)+\lambda[x,y]\bigr), \label{eq:rb}\\
[R(x),R(y)]&=-R\bigl(B_R(x,y)\bigr). \label{eq:arb}
\end{align}
At weight zero, it is convenient to write both signs as
$[R(x),R(y)]=\varepsilon R(B_R(x,y))$, where
$\varepsilon=1$ gives \eqref{eq:rb} and $\varepsilon=-1$
gives \eqref{eq:arb}. For each fixed $\lambda\ne0$, multiplication
by $\lambda^{-1}$ sends weight-$\lambda$ Rota--Baxter operators to
weight-one operators and preserves their degree. The same rescaling
applies to local and $2$-local maps.

\begin{definition}
Let $\mathcal S$ be a specified set of linear operators on
$\mathfrak g$. A linear map $T\colon\mathfrak g\to\mathfrak g$
is \emph{local with witnesses in $\mathcal S$} if each $x$ admits
$R_x\in\mathcal S$ with $T(x)=R_x(x)$. A map
$\Delta\colon\mathfrak g\to\mathfrak g$ is \emph{$2$-local with
witnesses in $\mathcal S$} if each pair $x,y$ admits $R_{x,y}\in\mathcal S$
with $\Delta(x)=R_{x,y}(x)$ and $\Delta(y)=R_{x,y}(y)$.
A $2$-local map is allowed to be nonlinear.
\end{definition}

Every $2$-local map is homogeneous in the scalar sense, meaning
$\Delta(tx)=t\Delta(x)$ for $t\in\C$, by testing the pair $(x,tx)$.
For a linear operator on a graded algebra, \emph{degree $k$} has the
separate meaning $R(\mathfrak g_n)\subseteq\mathfrak g_{n+k}$ for every $n$.

\begin{lemma}\label{lem:interpolation}
Let $E$ and $F$ be complex vector spaces. A map $h\colon E\to F$ is scalar-homogeneous if and only if for every $u,v\in E$, there exists a linear map $A\colon E\to F$ such that $A(u)=h(u)$ and $A(v)=h(v)$.
\end{lemma}

\begin{proof}
Suppose first that $h$ is scalar-homogeneous, so $h(tx)=th(x)$ for all $x\in E$ and $t\in\mathbb C$. In particular, $h(0)=0$. Let $u,v\in E$, we have two cases

\begin{enumerate}
\item If $u$ and $v$ are linearly independent, define $A_0\colon \operatorname{span}\{u,v\}\to F$ by $A_0(\alpha u+\beta v)=\alpha h(u)+\beta h(v)$. Extend $A_0$ to a linear map $A\colon E\to F$ by setting it to zero on a complementary subspace. Then $A(u)=h(u)$ and $A(v)=h(v)$.

\item If $u$ and $v$ are linearly dependent, assume without loss of generality that $u\neq 0$ and $v=tu$ for some $t\in\mathbb C$ (if both are zero, simply take $A=0$). Define $A_0\colon\mathbb C u\to F$ by $A_0(\alpha u)=\alpha h(u)$ and extend it to a linear map $A\colon E\to F$. By scalar homogeneity, $A(u)=h(u)$ and $A(v)=A(tu)=th(u)=h(v)$.
\end{enumerate}

Conversely, suppose the interpolation property holds. For any $x\in E$ and $t\in\mathbb C$, there exists a linear map $A\colon E\to F$ such that $A(x)=h(x)$ and $A(tx)=h(tx)$. By the linearity of $A$, we have $h(tx)=A(tx)=tA(x)=th(x)$. Hence, $h$ is scalar-homogeneous.
\end{proof}
\begin{lemma}\label{lem:rankone}
Let $v\in\mathfrak g$ be nonzero and $R_\varphi(x)=\varphi(x)v$,
where $\varphi\in\mathfrak g^*$. Then $R_\varphi$ satisfies the
weight-zero Rota--Baxter identity if and only if it satisfies the
anti-Rota--Baxter identity. These conditions are equivalent to
\[
\varphi(x)\varphi([v,y])-\varphi(y)\varphi([v,x])=0
\qquad\text{for all }x,y\in\mathfrak g.
\]
For $\varphi\ne0$, this is equivalent to
$\varphi\circ\ad v=b\varphi$ for some $b\in\C$.
\end{lemma}
\begin{proof}
Since the image of $R_\varphi$ is contained in $\C v$, we have
$[R_\varphi(x), R_\varphi(y)] = [\varphi(x)v, \varphi(y)v] = 0$ for all $x,y$.
Thus, both the weight-zero Rota--Baxter identity \eqref{eq:rb}, with $\lambda=0$
and the anti-Rota--Baxter identity \eqref{eq:arb} reduce to the condition
$R_\varphi(B_{R_\varphi}(x,y)) = 0$.

\noindent We see that
\[
B_{R_\varphi}(x,y) = [R_\varphi(x), y] + [x, R_\varphi(y)]
= \varphi(x)[v,y] + \varphi(y)[x,v].
\]
Applying $R_\varphi$ gives:
\[
R_\varphi(B_{R_\varphi}(x,y)) = \left( \varphi(x)\varphi([v,y]) - \varphi(y)\varphi([v,x]) \right) v.
\]
Since $v\ne0$, the identity holds if and only if the scalar coefficient vanishes for all $x,y$:
\[
\varphi(x)\varphi([v,y]) = \varphi(y)\varphi([v,x]).
\]
If $\varphi=0$, the condition is trivial. Assume $\varphi\ne0$. Choose $x_0\in\mathfrak g$ such that $\varphi(x_0)=1$.
Setting $y=x_0$ in the equation above yields:
\[
\varphi(x)\varphi([v,x_0]) = \varphi([v,x]).
\]
Let $b = \varphi([v,x_0])$. Then $\varphi([v,x]) = b\varphi(x)$ for all $x$, which means $\varphi\circ\ad v = b\varphi$.
Conversely, if $\varphi\circ\ad v = b\varphi$, then
$\varphi(x)\varphi([v,y]) = \varphi(x)b\varphi(y) = \varphi(y)b\varphi(x) = \varphi(y)\varphi([v,x])$,
so the condition holds.
\end{proof}

\begin{theorem}\label{thm:lineartwo-rankone}
Let $\mathfrak g$ be a complex Lie algebra. Let $\mathcal S$ be the set of
rank-one linear operators on $\mathfrak g$ satisfying either the weight-zero
Rota--Baxter or the anti-Rota--Baxter identity.
A linear map $T\colon\mathfrak g\to\mathfrak g$ of rank at most one is
$2$-local with witnesses in $\mathcal S$ if and only if $T\in\mathcal S$.
For a nonzero map $T(x)=\varphi(x)v$ this is
equivalent to $\varphi\circ\ad v\in\C\varphi$.
\end{theorem}
\begin{proof}
The zero map trivially satisfies the identities and serves as its own witness.
For a nonzero map $T(x)=\varphi(x)v$ with $v\ne0$ and $\varphi\ne0$,
Lemma~\ref{lem:rankone} shows that $T\in\mathcal S$ precisely when
$\varphi\circ\ad v = b\varphi$ for some $b\in\C$. When this condition holds, $T$ acts as its own witness for any pair, making it $2$-local.

Suppose now that $T$ is $2$-local with witnesses in $\mathcal S$.
If $\varphi\circ\ad v$ fails to be a scalar multiple of $\varphi$, then some $u\in\ker\varphi$ has the property that $w=[v,u]$ satisfies $\varphi(w)\ne0$.

For the pair $(u,w)$, we have $T(u)=0$ and $T(w)=\varphi(w)v \ne 0$.
The $2$-local condition provides a rank-one operator $R\in\mathcal S$ with $R(u)=0$ and $R(w)=\varphi(w)v$.
Since $R$ has rank one, it takes the form $R(z) = \psi(z)z_R$ for some $\psi\in\mathfrak g^*$ and $z_R\in\mathfrak g$.
The condition $R(u)=0$ forces $\psi(u)=0$ (the alternative $z_R=0$ would make $R$ the zero operator, contradicting $R(w)\ne0$).
From $R(w)=\varphi(w)v$, the vector $z_R$ must be proportional to $v$, say $z_R=c v$, with $\psi(w) = \varphi(w)/c$.

Since $R\in\mathcal S$, Lemma~\ref{lem:rankone} requires $\psi\circ\ad z_R = k\psi$ for some $k$.
Evaluating at $u$ gives $\psi([z_R, u]) = k\psi(u) = 0$.
But $[z_R, u] = c[v,u] = cw$, so $\psi(cw) = c\psi(w) = c(\varphi(w)/c) = \varphi(w)$.
This yields $\varphi(w)=0$, contradicting the choice of $u$.
The contradiction shows that $\varphi\circ\ad v$ must be proportional to $\varphi$.
\end{proof}
Let $W$ and $V$ denote the Witt and Virasoro algebras over $\mathbb C$, defined respectively by
\[
W=\bigoplus_{n\in\mathbb Z}\mathbb C L_n,
\qquad
V=\bigoplus_{n\in\mathbb Z}\mathbb C L_n\oplus\mathbb C C,
\]
equipped with the Lie brackets
\[
[L_m,L_n]_W=(m-n)L_{m+n}
\]
and
\[
[L_m,L_n]_V=(m-n)L_{m+n}
+\delta_{m+n,0}\frac{m^3-m}{12}C,
\qquad [C,V]=0.
\]
Each algebra carries the standard $\mathbb Z$-grading, with homogeneous components
\[
W_n=\mathbb C L_n,\qquad
V_n=
\begin{cases}
\mathbb C L_n,&n\ne0,\\
\mathbb C L_0\oplus\mathbb C C,&n=0.
\end{cases}
\]
All elements have finite support. The perfection of both algebras follows from the relations
\[
[L_0,L_n]=-nL_n\quad(n\ne0),\qquad
[L_1,L_{-1}]=2L_0,
\]
together with the identity in $V$,
\[
C=2\left([L_2,L_{-2}]-2[L_1,L_{-1}]\right).
\]

\begin{theorem}\label{thm:lzero}
Let $\mathfrak g \in \{W, V\}$. For both the weight-zero Rota--Baxter and anti-Rota--Baxter identities, the following hold.
\begin{enumerate}
\item Any linear map of the form $T(x)=\varphi(x)L_0$ is local, admitting homogeneous witnesses whose degrees may vary with $x$.
\item A map of this form is $2$-local with respect to the full class of operators satisfying the relevant identity if and only if $T$ itself satisfies that identity. This occurs precisely when $\varphi$ is supported on at most one homogeneous component.
\end{enumerate}
As a concrete illustration, the map given by $T(L_0)=T(L_1)=L_0$ and zero on all other basis elements is local, yet it fails to be $2$-local for either identity.
\end{theorem}
\begin{proof}
For any nonzero $x$, let $x_j$ be a nonzero homogeneous component. One can then find a linear functional $\psi$ supported on $\mathfrak g_j$ such that $\psi(x_j)=\varphi(x)$. Because $\ad L_0$ acts as $-j$ on $\mathfrak g_j$, the operator $R_\psi(x)=\psi(x)L_0$ serves as a witness of degree $-j$ by Lemma~\ref{lem:rankone}. For $x=0$, the zero operator provides a trivial witness.

Assume next that $T$ is $2$-local, and select homogeneous elements $u\in\mathfrak g_m$ and $v\in\mathfrak g_n$ with $m\ne n$. Any witness $R$ interpolating the pair $(u,v)$ must satisfy $R(u)=\varphi(u)L_0$ and $R(v)=\varphi(v)L_0$. A direct computation yields
\[
B_R(u,v)=m\varphi(v)u-n\varphi(u)v,\qquad
R(B_R(u,v))=(m-n)\varphi(u)\varphi(v)L_0.
\]
Since the images $R(u)$ and $R(v)$ commute, the bracket $[R(u),R(v)]$ vanishes. Either defining identity then forces $\varphi(u)\varphi(v)=0$. This requires $\varphi$ to vanish on all but at most one homogeneous component. Under this condition, Lemma~\ref{lem:rankone} guarantees that $T$ satisfies the relevant identity, allowing it to act as its own witness for any pair.
\end{proof}

\begin{corollary}\label{cor:local-vs-2local}
For $\mathfrak g \in \{W, V\}$, consider the map $T\colon\mathfrak g\to\mathfrak g$ given by
\[
T(x)=\varphi(x)L_0,
\qquad \varphi\in\mathfrak g^*.
\]
The following properties hold:
\begin{enumerate}
\item The map $T$ is local with respect to both the weight-zero Rota--Baxter and anti-Rota--Baxter identities. These witnesses may be selected to be homogeneous, even though their degrees are permitted to vary with the input element.

\item The following statements are equivalent:
\begin{enumerate}
\item[(a)] $T$ is $2$-local with Rota--Baxter witnesses;
\item[(b)] $T$ is $2$-local with anti-Rota--Baxter witnesses;
\item[(c)] $T$ satisfies both the weight-zero Rota--Baxter and anti-Rota--Baxter identities;
\item[(d)] $\varphi$ is supported on at most one homogeneous component of $\mathfrak g$.
\end{enumerate}
\end{enumerate}
As a direct consequence, whenever $\varphi$ has nonzero components in at least two distinct grades, the map $T$ remains local but fails to be $2$-local for either identity.
\end{corollary}

\begin{proposition}\label{prop:linear2center}
Consider a linear map $T\colon V\to V$ given by
\[
T(x)=f(x)L_0+g(x)C,
\qquad f,g\in V^*.
\]
Such a map is $2$-local with respect to either the weight-zero Rota--Baxter or the anti-Rota--Baxter identity precisely when one of the following holds:
\begin{enumerate}
\item $f=0$ and $g$ is arbitrary;
\item $f\ne0$ is supported on a single homogeneous component $V_j$, while $g$ is supported on $V_0$ and $V_j$.
\end{enumerate}
Whenever these conditions are met, $T$ automatically satisfies both identities.
\end{proposition}

\begin{proof}
Write $T(x)=f(x)L_0+g(x)C$. When $f=0$, the image of $T$ lies in the center, so both identities are satisfied trivially.

Assume $f\ne0$. Pick $u\in\ker f$ and set $w=[L_0,u]$. Any witness $R$ interpolating $(u,w)$ must satisfy $R(u)\in\C C$, while the $L_0$-component of $R(w)$ is $f(w)$. Because the images commute, $[R(u),R(w)]=0$, and a direct calculation gives $B_R(u,w)=-f(w)w$. Substituting these into either defining identity yields $f(w)T(w)=0$, which forces $f(w)=0$. This means $f\circ\ad L_0$ vanishes on $\ker f$, hence is a scalar multiple of $f$. The grading structure of $V$ then implies $f$ is supported on a single grade $j$.

Next, take $n\notin\{0,j\}$ and choose $x$ such that $f(x)\ne0$. Evaluating a witness at $(x,L_n)$ shows that $T(L_n)$ must be central, since $B_R(x,L_n)=-nf(x)L_n$ and the witness identity forces $T(L_n)=0$. It follows that $g\circ\ad L_0$ is supported at most on $V_j$, and vanishes entirely if $j=0$. When $j\ne0$, the component $V_j$ is one-dimensional, making $g\circ\ad L_0$ proportional to $f$.

Under these support conditions, a straightforward computation confirms that
\[
T(B_T(x,y))=f(x)T([L_0,y])-f(y)T([L_0,x])=0.
\]
Combined with the fact that the images of $T$ commute, this establishes both identities. The converse follows by reversing the argument: the prescribed support conditions ensure $f\circ\ad L_0$ and $g\circ\ad L_0$ are proportional to $f$, leading to the same vanishing calculation.
\end{proof}

\begin{remark}
Fix a nonzero integer $k$ and define the homogeneous operator $R_k(x)=\varphi_k(x)L_0$ of degree $k$ by
\[
\varphi_k(L_n)=\delta_{n,-k},\qquad
\varphi_k(C)=0\quad\text{on }V.
\]
A quick check shows that $\varphi_k([L_0,L_n])=-n\delta_{n,-k}=k\varphi_k(L_n)$. Because both sides of $\varphi_k\circ\ad L_0=k\varphi_k$ vanish on $C$ in the Virasoro case, Lemma~\ref{lem:rankone} guarantees that $R_k$ satisfies both weight-zero identities.

This operator and its nonzero scalar multiples are missing from the classification lists in \cite[Theorems 2.15 and 3.9]{Gao} and \cite[Theorems 2.15 and 2.18 in the arXiv version]{Azizov}. For the Witt algebra, the singleton output-index support $\{0\}$ is excluded from the congruence families by the requirement of a nonzero modulus, while the remaining families have different supports. In the Virasoro case, no operator with sole nonzero value $R_k(L_{-k})=L_0$ and $R_k(C)=0$ appears. The rank-one verification given here fills this gap for both algebras.
\end{remark}

\begin{proposition}\label{prop:quotient}
Take a nonzero element $v\in\mathfrak g$ and let $q\colon\mathfrak g\to\mathfrak g/[v,\mathfrak g]$ denote the canonical vector space quotient. Given any scalar-homogeneous function $h\colon\mathfrak g/[v,\mathfrak g]\to\C$, the map
\[
\Delta_h(x)=h(q(x))v
\]
provides a $2$-local weight-zero Rota--Baxter map as well as a $2$-local anti-Rota--Baxter map. Furthermore, $\Delta_h$ inherits its linearity properties directly from $h$; in particular, it is nonlinear whenever $h$ is.
\end{proposition}
\begin{proof}
Lemma~\ref{lem:interpolation} ensures that for any pair $x,y$, one can find a linear functional $\ell$ on the quotient space that agrees with $h$ at $q(x)$ and $q(y)$. Because $\ell\circ q$ annihilates $[v,\mathfrak g]$, the rank-one operator $R(x)=(\ell\circ q)(x)v$ satisfies both identities according to Lemma~\ref{lem:rankone}. The final claim about nonlinearity follows immediately from the surjectivity of $q$ and the assumption $v\ne0$.
\end{proof}
\begin{theorem}\label{thm:nonlinearzero}
Both $W$ and $V$ admit explicit nonlinear $2$-local weight-zero
Rota--Baxter maps that are also $2$-local anti-Rota--Baxter maps.
\end{theorem}
\begin{proof}
Let $v=L_0+L_1$. In both algebras, the adjoint action of $v$ on the basis elements is given by
\[
[v,L_n]=-nL_n+(1-n)L_{n+1}.
\]
Any potential Virasoro cocycle terms vanish here, since $m^3-m=0$ for $m=0,1$.
Consider the linear functionals $p$ and $q$ specified on the basis by
\[
p(L_n)=
\begin{cases}(-1)^n(1-n),&n\le0,\\0,&n>0,\end{cases}
\qquad
q(L_n)=
\begin{cases}(-1)^n(n-1),&n\ge2,\\0,&n<2,
\end{cases}
\]
with $p(C)=q(C)=0$ in the Virasoro case. Direct substitution yields
$-n p(L_n)+(1-n)p(L_{n+1})=0$, and an identical relation holds for $q$ at every integer $n$. Both functionals therefore annihilate $[v,\mathfrak g]$. They are linearly independent, as their evaluations on $L_0$ and $L_2$ produce the coordinate pairs $(1,0)$ and $(0,1)$, respectively.

Now introduce the function
\[
H(s,t)=
\begin{cases}s,&t=0,\\0,&t\ne0,
\end{cases}
\]
and set $\Delta(x)=H(p(x),q(x))\,v$. Because $H$ is scalar-homogeneous, Proposition~\ref{prop:quotient} guarantees that $\Delta$ is a $2$-local map for both weight-zero identities. Evaluating $\Delta$ on $L_0$, $L_2$, and $L_0+L_2$ yields $v$, $0$, and $0$, respectively, which confirms that the map is nonadditive.
\end{proof}

\section{Evaluation operators at nonzero weight}

At nonzero weight, the term $\lambda R([x,y])$ places strong restrictions on rank-one operators whose image lies in $\C L_0$. Classifying these operators naturally leads to an interpolation problem for Laurent polynomials.

\begin{theorem}\label{thm:ranklambda}
For any nonzero weight $\lambda$ and $\mathfrak g \in \{W, V\}$, the Rota--Baxter operators of weight $\lambda$ with image in $\C L_0$ consist of the zero operator together with the family $R_a$, $a\in\C^\times$, defined by
\[
R_a(L_m)=-\lambda a^m L_0,\qquad
R_a(C)=0\quad\text{in }V.
\]
\end{theorem}
\begin{proof}
Write $R(L_m)=c_mL_0$ for each $m\in\Z$, and in the Virasoro case, write $R(C)=dL_0$. Evaluating the defining identity on the pair $(L_m,L_n)$ in $W$ yields
\begin{equation}\label{eq:ranklambda}
(m-n)\bigl(c_mc_n+\lambda c_{m+n}\bigr)=0.
\end{equation}
In $V$, the left side of \eqref{eq:ranklambda} gains an additional term $\lambda d\,\delta_{m+n,0}(m^3-m)/12$, while the pair $(C,L_m)$ imposes the condition $mdc_m=0$ for all $m$. Should $d$ be nonzero, this forces $c_m=0$ for $m\ne0$. Testing the pair $(L_1,L_{-1})$ then gives $c_0=0$, and $(L_2,L_{-2})$ forces $d=0$, a contradiction. Consequently, equation \eqref{eq:ranklambda} governs both algebras.

Introducing the substitution $b_m=-c_m/\lambda$ transforms the recurrence into $b_{m+n}=b_m b_n$ for $m\ne n$. If $b_0$ is the only potentially nonzero term, the pair $(1,-1)$ immediately forces $b_0=0$. Otherwise, choosing $m\ne0$ with $b_m\ne0$ and evaluating at $(m,0)$ implies $b_0=1$, which in turn gives $b_m b_{-m}=1$ for all $m\ne0$. With $a=b_1$, the pair $(2,-1)$ produces $b_2=a^2$, and induction on the pairs $(m,1)$ for $m\ge2$ establishes $b_m=a^m$. Reciprocity extends this to negative indices. Conversely, the sequence $b_m=a^m$ satisfies every required equation, completing the classification.
\end{proof}

\begin{theorem}\label{thm:evallocal}
Given $\lambda\ne0$, restrict the class of witnesses to $\mathcal E_\lambda=\{0\}\cup\{R_a:a\in\C^\times\}$ from Theorem~\ref{thm:ranklambda}. Under this restriction:
\begin{enumerate}
\item The local maps with witnesses in $\mathcal E_\lambda$ are the zero map and the linear maps
\[
T(L_m)=-\lambda b_mL_0,\qquad b_0=1,\quad b_m\ne0
\ \ (m\ne0),\qquad T(C)=0\quad\text{in }V.
\]
\item The $2$-local maps with witnesses in $\mathcal E_\lambda$ are exactly the operators in $\mathcal E_\lambda$.
\end{enumerate}
\end{theorem}
\begin{proof}
For any local map, every output belongs to $\C L_0$, and in $V$ the value on $C$ is necessarily zero. Identifying vectors in the span of the $L_m$ with Laurent polynomials $p(z)=\sum_m x_mz^m$, the action of $T$ takes the form $T(p)=-\lambda F(p)L_0$ for some linear functional $F$. The locality condition demands that $F(p)$ either vanishes or is attained by $p$ at some nonzero complex argument. In particular, $F(1)\in\{0,1\}$.

If $F(1)=0$ but $F(z^m)=b\ne0$ for some $m\ne0$, choosing the polynomial $p(z)=b+z^m$ produces a nonzero value $F(p)=b$ that is unattainable on $\C^\times$. Thus $F(1)=0$ forces $F=0$. Similarly, if $F(1)=1$ and $F(z^m)=0$ for some $m\ne0$, the polynomial $p(z)=1+z^m$ yields a nonzero unattainable value, establishing the necessity of the stated conditions.

Conversely, assume $F(1)=1$ and $F(z^m)\ne0$ for all $m\ne0$. When $p$ is constant, its value is attained everywhere. If $p$ contains exactly one nonconstant term $b z^m$, the difference $p-F(p)$ retains that term alongside the nonzero constant coefficient $-bF(z^m)$. When $p$ has at least two nonconstant terms, they both survive in $p-F(p)$. In either nonconstant case, factoring out the smallest power of $z$ leaves a nonconstant polynomial with a nonzero constant term, which must possess a root in $\C^\times$.

For a $2$-local map $\Delta$, the evaluation $\Delta(L_1)$ selects a unique witness in $\mathcal E_\lambda$. A zero value selects the zero operator, while a nonzero value determines the parameter $a$. Applying the $2$-local condition to the pair $(L_1,x)$ for an arbitrary $x$ then shows that $\Delta$ must coincide with this specific witness everywhere.
\end{proof}

\begin{corollary}\label{cor:properlambda}
At each nonzero weight $\lambda$, both $W$ and $V$ admit a local
Rota--Baxter map that fails to be $2$-local. A concrete instance
is given by $T(L_0)=-\lambda L_0$, $T(L_m)=-2\lambda L_0$ for $m\ne0$,
and $T(C)=0$ in $V$.
\end{corollary}
\begin{proof}
Choosing $b_m=2$ for all $m\ne0$ in Theorem~\ref{thm:evallocal} yields the desired local map. To verify the failure of the $2$-local property, consider the pair $x=L_1-\frac12 L_0$ and $y=L_{-1}-\frac12 L_0$. Any valid witness $R$ for this pair must satisfy $R(x)=R(y)=-\frac{3\lambda}{2}L_0$. Given that $[L_1,L_{-1}]=2L_0$ in both algebras, the inner expression of the defining identity becomes
\[
B_R(x,y)+\lambda[x,y]=-2\lambda(x+y).
\]
Evaluating the two sides of \eqref{eq:rb} reveals a contradiction: the left side vanishes, while the right side produces $-2\lambda(R(x)+R(y))=6\lambda^2L_0$. This discrepancy shows that no weight-$\lambda$ operator can interpolate the pair, completing the argument.
\end{proof}
\subsection{Nonlinear two-point interpolation at nonzero weight}
The evaluation family $\mathcal{E}_\lambda$ is rigid under $2$-local interpolation, as established in Theorem~\ref{thm:evallocal}. To obtain nonlinear examples, this family can be combined with projections arising from decompositions into Lie subalgebras. Whenever a Lie algebra decomposes as a vector space direct sum $\mathfrak g=A\oplus B$ of Lie subalgebras, the operator $-\lambda P_A$ (where $P_A$ projects onto $A$ along $B$) satisfies the Rota--Baxter identity of weight $\lambda$. Writing $x=a+b$ and $y=a'+b'$, one computes $B_{-\lambda P_A}(x,y)+\lambda[x,y] =-\lambda[a,a']+\lambda[b,b']$, and applying $-\lambda P_A$ yields $\lambda^2[a,a']$, which is precisely the bracket of the two outputs.

\begin{theorem}\label{thm:nonlinearnonzero}
Let $\lambda\ne0$ and $\mathfrak g \in \{W, V\}$. For $c\in\C$, consider the map
\[
\Delta_c(x)=
\begin{cases}
cx,& x\in\C L_0,\\
0,& x\notin\C L_0.
\end{cases}
\]
The map $\Delta_c$ is a $2$-local Rota--Baxter operator of weight $\lambda$ precisely when $c\in\{0,-\lambda\}$. Consequently, both algebras admit a nonlinear $2$-local Rota--Baxter map at every nonzero weight.
\end{theorem}
\begin{proof}
The case $c=0$ is trivial. For necessity, evaluating the pair $(L_0,L_0+L_1)$ requires a witness $R$ satisfying $R(L_0)=cL_0$ and $R(L_1)=-cL_0$. Substituting these into the defining identity at $(L_0,L_0+L_1)$ yields the condition $0=-(c+\lambda)R(L_1)$, which forces $c=-\lambda$.

To establish sufficiency for $c=-\lambda$, consider the different types of pairs that must be interpolated. When both points lie outside $\C L_0$, the zero operator serves as a witness; when both lie in $\C L_0$, the operator $-\lambda\Id_{\mathfrak g}$ works. The remaining case involves a pair where one point is in $\C L_0$ and the other, $y$, lies outside it. Here, a witness is needed that maps $L_0$ to $-\lambda L_0$ and annihilates $y$.

Write $y=\sum_n y_nL_n$ in $W$ and $y=\sum_n y_nL_n+dC$ in $V$, and associate to it the Laurent polynomial $p(z)=\sum_n y_nz^n$. If $p=0$, the element $y$ is central, and any evaluation operator $R_a$ from Theorem~\ref{thm:ranklambda} provides the required witness. When $p$ contains at least two nonzero terms, it possesses a root $a\in\C^\times$: factoring out the lowest power of $z$ leaves a nonconstant polynomial with a nonzero constant term. The evaluation operator $R_a$ then maps $y$ to $-\lambda p(a)L_0=0$.

The remaining situation occurs when $p(z)=b z^n$ for some $b\ne0$. If $n=0$, the condition $y\notin\C L_0$ forces $\mathfrak g=V$ and $d\ne0$. In this scenario, set $A=\C L_0\oplus\bigoplus_{i>0}\C L_i$ and $B=\C y\oplus\bigoplus_{i<0}\C L_i$. Both spaces are Lie subalgebras, and their direct sum is $V$ because $L_0$ and $y$ are linearly independent in $V_0$. The projection operator $-\lambda P_A$ then interpolates the required values.

When $n\ne0$, a similar decomposition applies. For $n>0$, let $A=\operatorname{span}\{L_i:i\le0\}$ and $B=\operatorname{span}\{L_i:i>0\}$ in $W$, appending $C$ to $B$ in the Virasoro case. For $n<0$, reverse the roles by taking $A$ with $i\ge0$ and $B$ with $i<0$, again including $C$ in $B$ for $V$. In either case, both summands form Lie subalgebras, since the only way opposite indices can appear within a single half is if both are zero, where the cocycle vanishes. The corresponding projection witness $-\lambda P_A$ annihilates $y$ while mapping $L_0$ to $-\lambda L_0$.

Evaluating $\Delta_{-\lambda}$ on $L_0$, $L_1$, and $L_0+L_1$ produces $-\lambda L_0$, $0$, and $0$, respectively. This confirms that the map is nonadditive, and therefore nonlinear.
\end{proof}
\subsection{Rank-one operators with arbitrary image}

Allowing the image of the operator to span an arbitrary line requires relating codimension-one subalgebras to ordinary rank-one operators at nonzero weight. Subalgebras of finite codimension in the Witt and one-sided Witt algebras have been studied in \cite{Buzaglo}, primarily in the context of derivations and extensions. To bridge this with the current setting, define the evaluation functionals
\[
p_x(t)=\sum_n x_n t^n,\qquad E_a(x)=p_x(a)\quad(a\in\C^\times),
\]
for any element $x=\sum_n x_n L_n+\xi C$ (where the central term $\xi C$ is omitted for $W$).
Ondrus and Wiesner \cite[Proposition 2.3]{OndrusWiesner} classified the codimension-one Lie subalgebras of the Virasoro algebra, showing they are spanned by $C$ and the elements $L_j+cL_{j+1}$ for $j\in\Z$ and $c\in\C^\times$. Setting $a=-1/c$ yields
\[
E_a(L_j+cL_{j+1})=a^j(1+ca)=0,\qquad E_a(C)=0.
\]
These subalgebras therefore coincide exactly with the kernels of the functionals $E_a$, and the corresponding classification for the Witt algebra follows immediately by passing to the quotient by the center. A direct proof is provided below, as it produces a key identity needed for the subsequent rank-one classification.

\begin{lemma}\label{lem:codimone}
The codimension-one Lie subalgebras of $W$ and $V$ are precisely
the kernels of $E_a$, $a\in\C^\times$
\textup{(cf.~\cite[Proposition 2.3]{OndrusWiesner})}.
\end{lemma}
\begin{proof}
Suppose $\varphi\ne0$ is a linear functional whose kernel forms a Lie subalgebra. Pick an element $u$ such that $\varphi(u)=1$. Decomposing arbitrary elements $x$ and $y$ into their kernel components and multiples of $u$ yields the identity
\begin{equation}\label{eq:hyperplane}
\varphi([x,y])=\varphi(x)\varphi([u,y])
              -\varphi(y)\varphi([u,x]).
\end{equation}
In the Virasoro algebra $V$, assuming $\varphi(C)\ne0$ and setting $x=C$ in \eqref{eq:hyperplane} forces $\varphi([u,y])$ to be proportional to $\varphi(y)$. This would imply $\varphi([x,y])=0$ identically, contradicting the perfection of the algebra. Hence $\varphi(C)$ must vanish.

If $\varphi(L_0)=0$, substituting $x=L_0$ and $y=L_n$ into \eqref{eq:hyperplane} produces
\[
-n\varphi(L_n)
=-\varphi(L_n)\varphi([u,L_0]).
\]
This restricts $\varphi$ to having at most one nonzero coefficient $\varphi(L_j)$. However, selecting distinct integers $r,s\ne j$ with $r+s=j$ gives $L_r,L_s\in\ker\varphi$ while $[L_r,L_s]\notin\ker\varphi$, producing a contradiction.

It follows that $\varphi(L_0)\ne0$. Rescaling allows the assumption $\varphi(L_0)=1$, and setting $u=L_0$ in \eqref{eq:hyperplane} simplifies the relation. Defining $a_n=\varphi(L_n)$ for $n\in\Z$ transforms the identity into
\[
a_{m+n}=a_ma_n,\qquad m\ne n.
\]
For $n\ne0$, this immediately gives $a_na_{-n}=1$. Letting $a=a_1$, the pair $(m,n)=(2,-1)$ yields $a_2=a^2$, and induction on the pairs $(n,1)$ for $n\ge2$ establishes $a_n=a^n$. Reciprocity then determines the negative indices, confirming that $a_n=a^n$ for all $n\in\Z$ and thus $\varphi=E_a$.

Conversely, the functional $E_a$ satisfies \eqref{eq:hyperplane} with $u=L_0$, verifying that its kernel is indeed a Lie subalgebra.
\end{proof}

\begin{theorem}\label{thm:ranklambda-all}
For $\lambda\ne0$ and $\mathfrak g \in \{W, V\}$, the complete family of nonzero rank-one Rota--Baxter operators of weight $\lambda$ consists of the maps
\[
R_{a,v}(x)=-\lambda\frac{E_a(x)}{E_a(v)}v,
\qquad a\in\C^\times,\quad v\in\mathfrak g,\quad E_a(v)\ne0 .
\]
Each such operator annihilates the central element $C$ in $V$ and satisfies the quadratic relation $R^2=-\lambda R$. Equivalently, any nonzero rank-one operator of weight $\lambda$ satisfying \eqref{eq:rb} can be viewed as $-\lambda$ times the projection onto a line $\C v$, corresponding to a decomposition into Lie subalgebras of the form
\[
\mathfrak g=\ker E_a\oplus\C v,\qquad E_a(v)\ne0.
\]
\end{theorem}
\begin{proof}
Express the operator as $R(x)=\varphi(x)v$ for nonzero $v\in\mathfrak g$ and $\varphi\in\mathfrak g^*$. Evaluating the Rota--Baxter identity on elements $x,y\in\ker\varphi$ yields $\lambda\varphi([x,y])v=0$, which implies that $\ker\varphi$ is a Lie subalgebra. According to Lemma~\ref{lem:codimone}, this forces $\varphi=s E_a$ for some nonzero scalar $s$. Applying equation \eqref{eq:hyperplane} with $u=L_0$ and replacing $\varphi$ by $E_a$ produces the relation
\[
E_a([v,y])=E_a(v) E_a([L_0,y])-E_a(y)E_a([L_0,v]).
\]
A direct computation then shows that $R(B_R(x,y)+\lambda[x,y])$ evaluates to $s(sE_a(v)+\lambda)E_a([x,y])v$. Because the images of $R$ commute, the bracket of the outputs vanishes. The perfection of $\mathfrak g$ and the non-vanishing of $E_a$ dictate that the scalar factor must be zero, leading to the necessary and sufficient condition $sE_a(v)+\lambda=0$.

Substituting this back gives $R(v)=-\lambda v$, from which the quadratic relation follows immediately. To see the projection interpretation, recall from Lemma~\ref{lem:codimone} that $\ker E_a$ is a Lie subalgebra, while the line $\C v$ trivially forms an abelian Lie subalgebra. The condition $E_a(v)\ne0$ ensures that every $x\in\mathfrak g$ admits the unique decomposition
\[
x=\left(x-\frac{E_a(x)}{E_a(v)}v\right)
  +\frac{E_a(x)}{E_a(v)}v,
\]
where the first term lies in $\ker E_a$ and the second in $\C v$. Consequently, $-\lambda^{-1}R_{a,v}$ acts precisely as the projection onto $\C v$ along $\ker E_a$. This classification is exhaustive for nonzero rank-one Rota--Baxter operators, as their kernels must be among the codimension-one subalgebras identified above, and the defining identity uniquely fixes the scalar normalization.
\end{proof}
\begin{theorem}\label{thm:all-rank-one-witnesses}
At nonzero weight, a linear $2$-local map on $W$ or $V$ with
witnesses of rank at most one is an ordinary Rota--Baxter operator
of rank at most one. The image line of the witnesses is allowed
to vary with the pair.
\end{theorem}
\begin{proof}
Because the images of any two vectors under $T$ are linearly dependent, a nonzero map $T$ must have a fixed one-dimensional image, say $\C v$. For any vector $x_0$ with $T(x_0)\ne0$, Theorem~\ref{thm:ranklambda-all} implies that a witness interpolating the pair $(x_0,L_0)$ shares this image line $\C v$. Since $E_a(L_0)=1$, this witness evaluates to a nonzero multiple of $v$ on $L_0$, immediately forcing $T(L_0)\ne0$. An identical argument applied to the pair $(x_0,L_1)$ ensures that $T(L_1)$ is also nonzero.

The behavior of the parameter $a$ now depends on the polynomial $p_v$. When $p_v$ is nonconstant, the condition at $L_0$ constrains $a$ to the finite, nonempty solution set of $p_v(a)=d$, where the nonzero constant $d$ is determined by $T(L_0)$. Should $p_v$ be a nonzero constant instead, the evaluation at $L_1$ pins down $a$ uniquely. In both scenarios, pairing an arbitrary $x$ with the appropriate anchor element $L_i$ reveals that $T(x)$ coincides with $R_{a,v}(x)$ for one of finitely many operators $R_{a,v}$.

The algebra $\mathfrak g$ is covered by the finite union of linear subspaces $\ker(T-R_{a,v})$. Since $\C$ is an infinite field, no vector space can be expressed as a finite union of proper linear subspaces. The map $T$ must therefore coincide exactly with $R_{a,v}$ for some specific choice of $a$.
\end{proof}
\subsection{Linear two-point interpolation with unrestricted witnesses}

The subsequent analysis imposes no restrictions on the image or rank of the witnesses. A preliminary consequence of the weighted identity, which captures information beyond the two prescribed values, is established below.

\begin{lemma}\label{lem:derived-kernel}
Let $R$ be a weight-$(-1)$ Rota--Baxter operator on a Lie
algebra, and put $S=I-R$. If $[R(x),R(y)]=0$, then $R$
vanishes on the derived algebra of the Lie subalgebra
$H$ generated by $S(x),S(y)$.
\end{lemma}

\begin{proof}
Evaluating the defining identity yields $R([S(x),S(y)])=0$. For any $z\in\ker R$, applying the same identity to the pair $(x,z)$ produces $R([S(x),z])=0$, with the analogous relation holding for $S(y)$. Since the kernel of $R$ forms a Lie subalgebra containing the bracket of the two generators and remains stable under their adjoint actions, it must contain the ideal generated by this bracket. The corresponding quotient being abelian identifies this ideal as $[H,H]$, establishing the inclusion $[H,H]\subseteq\ker R$.
\end{proof}

\begin{proposition}\label{prop:rankone-idempotent}
Let $\lambda\ne0$. Every nonzero rank-one linear $2$-local
weight-$\lambda$ Rota--Baxter map on $W$ or $V$, with
unrestricted witnesses, satisfies $T^2=-\lambda T$.
Furthermore, its kernel contains no pair generating the whole
Lie algebra.
\end{proposition}
\begin{proof}
Normalizing to weight $-1$ allows the map to be expressed as $T(x)=F(x)v$. The condition $F(v)\ne1$ renders the operator $S_T=I-T$ invertible. Given any generating pair $u,w$ of $\mathfrak g$, setting $x=S_T^{-1}u$ and $y=S_T^{-1}w$ and evaluating an ordinary witness $R$ at $(x,y)$ yields commuting outputs with $(I-R)x=u$ and $(I-R)y=w$. According to Lemma~\ref{lem:derived-kernel}, $R$ must vanish on $[\mathfrak g,\mathfrak g]=\mathfrak g$. This forces $T(x)=T(y)=0$, and therefore $F(u)=F(w)=0$.

The elements comprising these generating pairs span $\mathfrak g$, a fact verifiable through explicit constructions in both algebras. For any $n\ge2$, the elements $L_n$ and $L_{-(n+1)}$ generate the algebra: their bracket produces $L_{-1}$, and repeated brackets with $L_{-1}$ yield $L_1, L_2$, and $L_0$, while further brackets with $L_1$ produce $L_{-2}$. The subset $\{L_{\pm1}, L_{\pm2}\}$ generates all $L_j$, and in $V$ the center emerges from $[L_2,L_{-2}]$. Index reflection provides generating pairs containing each $L_n$ for $n\le-2$.

The pair $L_1, L_{-2}+L_2$ is generating because four applications of $\ad L_1$ to its second entry produce a nonzero multiple of $L_6$. Subsequent applications yield all $L_j$ for $j\ge6$. Bracketing $L_{-2}+L_2$ with $L_6$ and then with $L_4$ isolates $L_4$ and $L_2$, respectively, thereby obtaining $L_{-2}$ and all remaining generators. The reflected pair handles $L_{-1}$. The pair $L_0, L_{-2}+L_3$ generates because $\ad L_0$ separates $L_{-2}$ and $L_3$, which generate by the preceding argument or reflection. Within $V$, substituting $L_0+C$ for $L_0$ in this pair yields an additional generating pair, establishing the spanning property.

This forces $F=0$, producing a contradiction. It follows that $F(v)=1$, yielding $T^2=T$ upon normalization. Should $u,w\in\ker F$ generate $\mathfrak g$, a witness at $(u+v,w)$ would map these vectors to $v$ and $0$, satisfying $(I-R)(u+v)=u$ and $(I-R)w=w$. Application of the same lemma would force $R=0$, again a contradiction. Rescaling restores the original weight, completing the proof.
\end{proof}

\begin{theorem}\label{thm:unrestricted-lzero-nonzero}
Let $\lambda\ne0$ and $\mathfrak g\in\{W, V\}$. Every linear
$2$-local weight-$\lambda$ Rota--Baxter map with image in
$\C L_0$ is an ordinary Rota--Baxter operator, even with
arbitrary witnesses. Such a map is either zero or has the form
$T(x)=-\lambda E_a(x)L_0$ for some $a\ne0$.
\end{theorem}
\begin{proof}
Normalizing to weight $-1$ by scaling each map by $-1/\lambda$ allows the operator to be expressed as $T(x)=F(x)L_0$, where $b_n=F(L_n)$ and, in the Virasoro case, $d=F(C)$. For a fixed $m>0$, the elements
\[
X=L_m,\quad Y=L_{-m},\quad
Z=L_0+\frac{m^2-1}{24}C
\]
in $V$ (with $Z=L_0$ on $W$) satisfy the commutation relations $[X,Y]=2mZ$, $[Z,X]=-mX$, and $[Z,Y]=mY$. The adjoint actions of $Z$ and $L_0$ coincide. Setting $b=F(Z)$, $a=F(X)$, and $c=F(Y)$, the evaluation of a witness at $(Z,X)$ yields $a(b-1)=0$, while a witness at $(Z,Y)$ gives $c(b-1)=0$. The goal is to show that either $a=b=c=0$ or $b=1$ with $ac=1$.

When $b\ne1$, the preceding equations force $a=c=0$. Evaluating a witness at the pair $x=X+sZ$ and $y=Y+tZ$, where $(b-1)st=-1$, produces images that are scalar multiples of $L_0$. The inner expression $B_R(x,y)-[x,y]$ evaluates to
\[
m\big((b-1)tX+(b-1)sY-2Z\big)
=m(b-1)(t x+s y).
\]
Applying $R$ to this expression yields $-2mb L_0$, which necessitates $b=0$.

For $b=1$ and $(a,c)\ne(0,0)$, the choice of $s,t$ satisfying $cs+at=-2$ makes the inner expression for the same pair equal to $m(cX+aY-2Z)=m(cx+ay)$. The image of this expression is $2m(ac-1)L_0$, dictating that $ac=1$. Should $a=c=0$ instead, evaluating at $x=X+Z$ and $y=Y+Z$ gives images that are both $L_0$, while the inner expression becomes $-2m Z$. This forces $R(Z)=0$, which in turn implies $R(X)=L_0$. Applying the witness identity to the pair $(Z,X)$ then requires $R(X)=0$, producing a contradiction.

For the Virasoro algebra, a witness at $(C,L_n)$ for $n\ne0$ imposes the condition $d b_n=0$. If $d\ne0$, all coefficients $b_n$ for $n\ne0$ must vanish. The established claim for $m=1$ then gives $b_0=0$, while the case $m=2$ yields $b_0+d/8=0$, a contradiction. Thus $d=0$. For a nonzero map $T$, the claim now provides the relations
\[
b_0=1,\qquad b_m b_{-m}=1\quad(m\ne0).
\]

To establish the multiplicativity of the sequence, it suffices to show $b_m=a^m$ for all $m\ge1$, where $a=b_1$. Supposing $b_m\ne a^m$ for some $m\ge2$, the elements $u=L_{-1}-b_{-1}L_0$ and $w=L_m-b_m L_0$ satisfy $F(u)=F(w)=0$. Both vectors reside in the one-sided Witt subalgebra spanned by $L_n$ for $n\ge-1$, which has no central terms. Identifying this subalgebra with polynomial vector fields $L_n=-z^{n+1}\partial_z$ and shifting the coordinate to $t=z-a$ transforms the elements into
\[
u=b_{-1}t\partial_t,\qquad
w=\bigl(-(t+a)^{m+1}+b_m(t+a)\bigr)\partial_t.
\]
The coefficients of $t^{m+1}$ and $t^0$ in the polynomial defining $w$ are $-1$ and $a(b_m-a^m)$, respectively, both of which are nonzero. The Lie algebra generated by $u$ and $w$, denoted $H$, satisfies
\[
[u,t^j\partial_t]=b_{-1}(j-1)t^j\partial_t\qquad (j\ge0),
\]
since $b_{-1}=a^{-1}$. These eigenvalues being distinct, polynomial interpolation in $\ad u$ isolates every nonzero monomial component of $w$ inside $H$. In particular, $\partial_t$ and $t^{m+1}\partial_t$ belong to $H$. Repeated bracketing with $\partial_t$, utilizing the relation $[\partial_t,t^j\partial_t]=jt^{j-1}\partial_t$ for $j\ge1$, produces $t^2\partial_t$ and $t\partial_t$ within $H$. This yields
\[
t\partial_t=\frac12[\partial_t,t^2\partial_t]\in[H,H],
\qquad
\partial_t=-\frac{1}{b_{-1}}[u,\partial_t]\in[H,H].
\]
Every component of $w$ other than its degree-one term also lies in $[H,H]$, as it possesses a nonzero $\ad u$ eigenvalue. Consequently, $u$, $w$, and $L_0=-(t+a)\partial_t$ are all contained in $[H,H]$.

An unrestricted witness at the pair $(u+L_0,w)$ must satisfy $R(u+L_0)=L_0$ and $R(w)=0$. Thus $S(u+L_0)=u$ and $S(w)=w$. Because $[R(u+L_0),R(w)]=0$, Lemma~\ref{lem:derived-kernel} dictates that $R$ vanishes on $[H,H]$. The inclusion $u+L_0\in[H,H]$ then implies $R(u+L_0)=0$, contradicting the requirement $R(u+L_0)=L_0$. This forces $b_m=a^m$ for all $m\ge1$, and reciprocity extends the relation to negative indices, completing the proof.
\end{proof}
\section{Homogeneous and Degree-Zero Witnesses}
\label{sec:homogeneous}

This section imposes degree conditions on the witnesses. A prescribed degree forces rigidity on the Witt algebra, leading to a complete description for degree-zero witnesses on the Virasoro algebra. This rigidity then extends to linear $2$-local maps with arbitrary homogeneous witnesses on both algebras.

\subsection{Prescribed degree on the Witt algebra}
On the Witt algebra, agreement at a single vector whose support contains all relevant indices determines the corresponding coefficients of a witness. This property applies to both the local and $2$-local problems.

\begin{theorem}\label{thm:wittdegree}
For any fixed $k\in\Z$, every local map and every $2$-local map
on $W$ with degree-$k$ witnesses is an operator of degree $k$
satisfying the corresponding identity. This holds for the Rota--Baxter
identity at each weight and for the anti-Rota--Baxter identity.
\end{theorem}
\begin{proof}
For a local linear map, evaluation at $L_m$ yields
$T(L_m)=t_mL_{m+k}$. For a fixed pair $(L_m,L_n)$, the
weight-$\lambda$ Rota--Baxter identity involves only coefficients
with indices in the set
\[
\{m,n,m+n+k,m+n\}.
\]
The unweighted bracket terms inside the witness have
degree $m+n+k$, while the weighted term has degree $m+n$. The
same set of indices suffices for the anti-Rota--Baxter identity.
Applying the locality condition to the sum of the basis vectors at these
distinct indices shows that the degree requirement keeps their image
components distinct. A single witness then provides $t_j$ at every
index in the set, and the identity for $T$ at $(L_m,L_n)$ follows
from that of the witness. Bilinearity extends this to all pairs.

Suppose $\Delta$ is $2$-local with the prescribed degree, with
$\Delta(L_m)=t_mL_{m+k}$. For an arbitrary
element $x=\sum_j x_jL_j$, a witness at $(x,x)$ reveals that the support
of $\Delta(x)$ lies in the shift by $k$ of the support of $x$.
For each $m$ in the support of $x$, a witness at $(L_m,x)$
forces the coefficient of $L_{m+k}$ in $\Delta(x)$ to be $t_m x_m$.
It follows that $\Delta(x)=\sum_m t_mx_mL_{m+k}$, establishing the linearity of $\Delta$.
This map satisfies the local condition, so the first part of the argument applies.
\end{proof}

\begin{proposition}\label{prop:weightdeg}
If $\lambda\ne0$, then on $W$ or $V$ every nonzero homogeneous
Rota--Baxter operator of weight $\lambda$ has degree zero.
\end{proposition}
\begin{proof}
Given a homogeneous operator $R$ of degree $k$, evaluating on homogeneous inputs of
degrees $m$ and $n$ shows that the term $\lambda R([x,y])$ has degree $m+n+k$,
whereas all other terms in \eqref{eq:rb} have degree $m+n+2k$.
When $k\ne0$, this degree mismatch forces $R([x,y])=0$ for all homogeneous inputs.
The perfection of the algebra then implies $R=0$.
\end{proof}

\begin{corollary}
At any nonzero weight, every local or $2$-local Rota--Baxter map
on $W$ with homogeneous witnesses is a degree-zero Rota--Baxter
operator, even when the degree of a witness is allowed to vary.
\end{corollary}

\subsection{Degree-zero witnesses on the Virasoro algebra}
Setting $U=V_0=\C L_0\oplus\C C$, local rigidity in degree zero is established first. The $2$-local maps are then characterized in terms of their action on $U$ and the scalar values at the remaining homogeneous components.

\begin{proposition}\label{prop:virlocal}
Every local map on $V$ with degree-zero witnesses is a
degree-zero operator satisfying the corresponding identity,
for each Rota--Baxter weight and for the anti-Rota--Baxter identity.
\end{proposition}
\begin{proof}
Given such a map $T$, locality ensures the preservation of all graded components. Because both defining identities are bilinear for a linear $T$, it suffices to consider homogeneous inputs. When both inputs lie in $U$, all bracket expressions vanish. For inputs $u\in U$ and $L_m$ with $m\ne0$, a witness at $u+L_m$ agrees with $T$ on $u$ and $L_m$. All inner bracket expressions lie in $\C L_m$, and this witness agrees with $T$ on that line, establishing the identity on the pair.

For $L_m,L_n$ with $m,n\ne0$ and $m+n\ne0$, a witness evaluated on the sum of the basis vectors at the distinct indices $m,n,m+n$ suffices. In the remaining case $n=-m$, setting $u_m=[L_m,L_{-m}]\in U$ allows a witness at $L_m+L_{-m}+u_m$ to agree with $T$ on these three vectors. Every inner bracket expression is a scalar multiple of $u_m$, as the images of $L_m,L_{-m}$ are scalar multiples of those vectors. Agreement on $u_m$ then proves the identity.
\end{proof}

For a degree-zero operator on $V$, the sequence of coefficients
$(s_n)_{n\ne0}$ in $R(L_n)=s_n L_n$ is termed its \emph{profile}.
Given a prescribed identity and an allowed profile $s$,
the set $\mathcal A_s\subseteq\End(U)$ comprises the permitted
restrictions of the corresponding ordinary operators to $U$.

\begin{lemma}\label{lem:profiles}
Assume the set of allowed profiles is finite. A map $\Delta$ on $V$
is $2$-local with degree-zero witnesses if and only if it has the form
\[
\Delta\!\left(u+\sum_{n\ne0} x_nL_n\right)
=h(u)+\sum_{n\ne0}s_nx_nL_n,\qquad u\in U,
\]
where $s$ is an allowed profile and $h\colon U\to U$ is
$2$-local with witnesses in $\mathcal A_s$.
\end{lemma}
\begin{proof}
A witness at $(L_n,x)$ determines the degree-$n$ component
of $\Delta(x)$ from $\Delta(L_n)=s_nL_n$ for $n\ne0$.
A witness at $(u,x)$, where $u$ is the degree-zero component
of $x$, yields the degree-zero component of $\Delta(x)$ as
$h(u)=\Delta(u)$. The displayed decomposition thus holds.

Selecting a finite set $F$ of nonzero grades that distinguishes
every pair of allowed profiles (with $F=\varnothing$ when only one profile is possible) and setting $z=\sum_{n\in F}L_n$, a witness at $(z,z)$ reveals that one allowed profile agrees
with $(s_n)$ on $F$. For any $n\notin F$, a witness at
$(z+L_n,z+L_n)$ shows that this same profile must also agree
at $n$, confirming that $s$ is an allowed profile. For $u,v\in U$, a
witness at $(z+u,z+v)$ must possess profile $s$, meaning its restriction
to $U$ belongs to $\mathcal A_s$ and interpolates $h$.
Conversely, a witness for the two degree-zero components,
extended using the common profile $s$, agrees with $\Delta$
on the given pair.
\end{proof}

\begin{theorem}\label{thm:virzero}
For the weight-zero Rota--Baxter and anti-Rota--Baxter identities,
the $2$-local maps on $V$ tested against degree-zero witnesses are
exactly the maps
\[
\Delta\!\left(u+\sum_{n\ne0}x_nL_n\right)=h(u),
\qquad u\in U,
\]
where $h\colon U\to U$ is an arbitrary scalar-homogeneous map.
\end{theorem}
\begin{proof}
The homogeneous degree-zero classifications
\cite[Theorem 3.4]{Gao} and
\cite[Theorem 2.17 in the arXiv version]{Azizov}
yield the zero profile and $\mathcal A_0=\End(U)$ for the respective
identities. A direct verification proceeds as follows. Expressing
$R(L_n)=s_n L_n$ for $n\ne0$ and denoting the $L_0$
coefficients of $R(L_0)$ and $R(C)$ by $a$ and $b$, respectively, the pair $(L_0,L_n)$ at weight zero gives $s_n^2=0$. For the anti-Rota--Baxter
identity, the same pair yields $s_n(s_n+2a)=0$, while the pair
$(C,L_n)$ gives $bs_n=0$. If $s_m\ne0$ for some $m\ne0$,
then $a\ne0$ and $b=0$. The assumption $s_{-m}=0$ leads to a contradiction, as the $L_0$ component
of the identity at $(L_m,L_{-m})$ would give $2mas_m=0$. Hence $s_{-m}=-2a$. If $s_{2m}=0$,
the identity at $(L_{2m},L_{-m})$ would produce
$s_{-m}s_m=0$, forcing $s_{2m}=-2a$. The pair $(L_m,L_{2m})$
then gives $4a^2=4as_{3m}$, which is impossible since
$s_{3m}\in\{0,-2a\}$. This establishes that the profile is zero. Every linear map on $U$ extended by zero off degree zero
satisfies the identities: its images commute, and every inner
bracket with a vector of nonzero degree is annihilated.
The conclusion follows from Lemmas~\ref{lem:profiles}
and \ref{lem:interpolation}.
\end{proof}

\begin{theorem}\label{thm:virlambda}
Let $\lambda\ne0$. After dividing by $\lambda$, a $2$-local
Rota--Baxter map on $V$ with homogeneous witnesses has the form
of Lemma~\ref{lem:profiles}. Its profile is \(-1\) on one of the
sets \(D\) below and \(0\) on \(\Z^\times=\Z\setminus\{0\}\)
outside \(D\). The degree-zero map \(h\) is precisely as follows.
\begin{center}
\begin{tabular}{@{}ll@{}}
\toprule
Set \(D\) of nonzero grades & Condition on \(h\)\\
\midrule
\(\varnothing\) & \(h=0\)\\
\(\Z^\times\) & \(h=-\Id_U\)\\
\(\{n\ge2\}\) or \(\{n\le-2\}\) &
 \(h\) linear, \(h(L_0)=0\)\\
Complements in \(\Z^\times\) of the preceding two sets &
 \(h\) linear, \(h(L_0)=-L_0\)\\
\(\{n>0\}\) or \(\{n<0\}\) & \(h\) scalar-homogeneous\\
\bottomrule
\end{tabular}
\end{center}
\end{theorem}
\begin{proof}
Normalizing to weight one allows Proposition~\ref{prop:weightdeg} to reduce
the homogeneous witnesses to degree zero.
The eight profiles and their allowed linear blocks on $U$
follow from \cite[Theorem 3.18]{Gao}. The all-zero and all-minus-one
profiles have fixed blocks $0$ and $-\Id_U$, respectively. For
\(\{n\ge2\}\) and \(\{n\le-2\}\), the allowed blocks consist of all $A$
with $A(L_0)=0$. For their complements, they consist of all $A$ with
$A(L_0)=-L_0$. For the two sign profiles, all $A\in\End(U)$
are allowed.

Applying Lemma~\ref{lem:profiles} requires characterizing
$2$-local interpolation when $A(L_0)$ is fixed to a prescribed
value $b\in U$. The necessity of scalar homogeneity and $h(L_0)=b$
follows by testing pairs on each line. If $u,v$ are independent
in $U$, the linear map with values $h(u),h(v)$ is determined,
so the prescribed value at $L_0$ may impose an additional
compatibility condition. This condition, in fact, forces $h$ to be linear.
Subtracting any linear map $A_0$ with $A_0(L_0)=b$ reveals that
each new witness factors through the one-dimensional space
$U/\C L_0$. For any $u,v$ with the same image in this quotient,
a shared witness gives the same value at $u$ and $v$. Thus $h-A_0$
factors through the quotient and is scalar-homogeneous, hence
linear. Conversely, each such linear map serves as its own witness.
For profiles with all blocks allowed,
Lemma~\ref{lem:interpolation} yields all scalar-homogeneous maps.
Combining these alternatives proves the classification, with
linearity required in the two rows possessing a prescribed value at
$L_0$.
\end{proof}

\begin{example}\label{ex:virlambda}
For any $\lambda\ne0$, selecting the profile $-\lambda$ in positive
degrees and $0$ in negative degrees, and defining the map on $U$ by
\[
h(aL_0+bC)=
\begin{cases}aL_0,&b=0,\\0,&b\ne0,
\end{cases}
\]
produces a scalar-homogeneous and nonlinear function $h$. The resulting map
is $2$-local at weight $\lambda$ with degree-zero witnesses by
Theorem~\ref{thm:virlambda}. Pairing this same $h$ with the zero
profile yields a $2$-local example for weight zero and for the
anti-Rota--Baxter identity via Theorem~\ref{thm:virzero}.
\end{example}
\subsection{Linear maps with homogeneous witnesses}

On the Witt algebra, a prescribed degree forces every $2$-local map to be linear by Theorem~\ref{thm:wittdegree}. For linear maps on the Virasoro algebra, the degree of a witness is also permitted to depend on the pair.

\begin{theorem}\label{thm:linear-homogeneous}
Let $\mathfrak g \in \{W, V\}$. A linear $2$-local map with
homogeneous witnesses is a homogeneous operator satisfying the
corresponding identity. This holds for every Rota--Baxter
weight and for the anti-Rota--Baxter identity.
\end{theorem}
\begin{proof}
For a nonzero map $T$, linearity guarantees the existence of a homogeneous vector $a$ such that $T(a)\ne0$. Evaluating a witness at $(a,a)$ reveals that $T(a)$ resides in a single graded component. Any homogeneous witness interpolating $(a,x)$ must therefore share this degree, denoted $k$. This makes $T$ a local map with degree-$k$ witnesses, and testing homogeneous vectors confirms that $T$ itself has degree $k$. On $W$, Theorem~\ref{thm:wittdegree} applies directly. On $V$ with $k=0$, Proposition~\ref{prop:virlocal} resolves the case. According to Proposition~\ref{prop:weightdeg}, the remaining task is to analyze $V$ with $k\ne0$ for the identities $[T(x),T(y)]=\varepsilon T(B_T(x,y))$, where $\varepsilon=\pm1$. Setting $U=V_0$ and $w=B_T(x,y)$ prepares the notation for the remaining cases.

When neither homogeneous input has degree zero, inputs of equal degree are proportional, rendering the identity automatic. Otherwise, among the graded components containing $x$, $y$, and $w$, each is one-dimensional except possibly the one containing $w$. Forming a sum of basis vectors, one from each relevant component to span the inputs and the $w$-component present in that grade, allows locality at this sum to produce a degree-$k$ witness agreeing with $T$ on $x$, $y$, and $w$. An identical argument applies to the pair $(u,L_n)$ with $u\in U$ and $n\notin\{0,-k\}$, as only $u$ can reside in $U$.

For the pair $(u,L_{-k})$, the condition $T(u)=0$ yields $w=0$ because $T(L_{-k})\in U$ and $U$ is abelian. When $T(u)\ne0$, evaluating a homogeneous witness at $(u,L_{-k}+K)$, with $K=[L_k,L_{-k}]\in U$, provides the necessary interpolation. The degree of this witness is forced to be $k$ by its evaluation on $u$. Separation of grades at the second input ensures agreement with $T$ on $u$, $L_{-k}$, and $K$. Since $w=[T(u),L_{-k}]\in\C K$, the identity holds.

When both inputs lie in $U$, their images and $w$ all belong to $\C L_k$. If $T(L_k)=0$, the identity is satisfied trivially. Otherwise, a degree-$k$ witness $R$ evaluated at $C+L_k$ satisfies $R(C)=T(C)$ and $R(L_k)=T(L_k)\ne0$. Applying the witness identity to $(C,L_0)$ yields $R([R(C),L_0])=0$, given that $C$ is central and both outputs lie in $\C L_k$. The relation $[L_k,L_0]=kL_k$ with $k\ne0$ then forces $T(C)=0$. For inputs in $U$, bilinearity and the centrality of $C$ dictate that $B_T(x,y)=0$, completing the verification of the identity on all homogeneous pairs and hence on $V$.
\end{proof}
\section{Central extensions and linear two-local counterexamples}

The central extension $V\to W$ exerts a measurable influence on the
linear $2$-local problem. An exact lifting criterion for ordinary operators and its interpolation consequences are established first, followed by the construction of a proper linear $2$-local operator of rank two.

\subsection{Descent and lifting of operators}

Denoting the canonical projection by $\pi\colon V\to W$ and utilizing the
vector-space identification $V=W\oplus\C C$, the Lie bracket is expressed as
\[
[x,y]_V=[x,y]_W+\omega(x,y)C,\qquad
\omega(L_m,L_n)=\delta_{m+n,0}\frac{m^3-m}{12}.
\]
An operator is termed center-preserving if it maps $\C C$ into
$\C C$. To treat both identities simultaneously, the parameter $\varepsilon=1$ is paired with an arbitrary weight $\lambda$ for the ordinary
Rota--Baxter identity, while $\varepsilon=-1$ and $\lambda=0$ correspond to the
anti-Rota--Baxter identity. Given a linear map $S$ on $W$, the associated alternating bilinear forms are
\begin{align*}
\beta_S(x,y)&=[S(x),y]_W+[x,S(y)]_W+\lambda[x,y]_W,\\
\eta_S(x,y)&=\omega(S(x),y)+\omega(x,S(y))+\lambda\omega(x,y),\\
\theta_S(x,y)&=\omega(S(x),S(y)).
\end{align*}
These alternating forms are also regarded as linear maps
on $\bigwedge^2 W$.

\begin{theorem}\label{thm:lift}
A center-preserving linear operator on $V$ can be written uniquely
as
\[
R(x+tC)=S(x)+(\ell(x)+t\mu)C,\qquad
S\in\End(W),\quad\ell\in W^*,\quad \mu\in\C.
\]
It satisfies the selected identity if and only if $S$ satisfies
that identity on $W$ and
\begin{equation}\label{eq:lift}
\ell\circ\beta_S=\varepsilon\theta_S-\mu\eta_S.
\end{equation}
In particular, an ordinary operator $S$ on $W$ has a
center-preserving lift with $R(C)=\mu C$ if and only if
\[
(\varepsilon\theta_S-\mu\eta_S)|_{\ker\beta_S}=0.
\]
For fixed $\mu$, whenever a lift exists the permissible
functionals $\ell$ form an affine space with direction
$\operatorname{Ann}(\operatorname{im}\beta_S)$.
\end{theorem}
\begin{proof}
Evaluating the defining identity for $R$ on a pair $(x,y)$ with $x,y\in W$ yields two vector-space components: $[Sx,Sy]_W=\varepsilon S(\beta_S(x,y))$ and $\theta_S(x,y)=\varepsilon(\ell(\beta_S(x,y))+\mu\eta_S(x,y))$. Pairs involving a central input impose no additional constraints, as $R$ preserves the center, establishing \eqref{eq:lift}. A linear functional on $\bigwedge^2W$ factors through $\beta_S$ if and only if it annihilates $\ker\beta_S$. Under this condition, $\ell$ is defined on $\operatorname{im}\beta_S$ via this factorization and extended linearly to $W$. The difference between any two such extensions necessarily annihilates $\operatorname{im}\beta_S$, completing the characterization of the permissible functionals.
\end{proof}
\begin{example}\label{ex:notliftable}
An ordinary weight-zero Rota--Baxter operator on $W$ exists that admits no center-preserving lift to $V$, even when arbitrary central coefficients are permitted. The operator given by
\[
S(L_m)=
\begin{cases}
\dfrac{1}{m+2}L_{m+1},&m\text{ odd},\\
0,&m\text{ even},
\end{cases}
\]
satisfies the weight-zero identity. For odd $m$ and $n$, the defining identity reduces to
\[
\frac{m-n}{(m+2)(n+2)}
=\frac{1}{m+n+3}
\left(\frac{m-n+1}{m+2}+\frac{m-n-1}{n+2}\right),
\]
while for other parities both sides vanish identically. Evaluating the lifting condition for a nonzero even $j$ on the pair $x=L_{j-1}$ and $y=L_{-j-1}$ yields
\[
\beta_S(x,y)=-\frac{2j}{j^2-1}L_{-1},\qquad
\eta_S(x,y)=0,\qquad
\theta_S(x,y)=-\frac{j}{12}.
\]
Equation \eqref{eq:lift} then requires $\ell(L_{-1})=(j^2-1)/24$. Because this value differs for $j=2$ and $j=4$, no such functional $\ell$ can exist, precluding a lift.
\end{example}

\begin{proposition}\label{prop:descent}
A local linear map on $V$ with center-preserving witnesses descends to a local linear map on $W$. A possibly nonlinear $2$-local map on $V$ with center-preserving witnesses descends to a $2$-local map on $W$.
\end{proposition}
\begin{proof}
For a linear local map $T$, evaluating a witness at $C$ reveals that $T(C)\in\C C$. Linearity then ensures that $\overline T(\pi z)=\pi T(z)$ is well-defined. In the nonlinear $2$-local setting, any witness interpolating $(z,z+tC)$ produces images whose difference lies in $\C C$, rendering $\overline\Delta(\pi z)=\pi\Delta(z)$ equally well-defined. According to Theorem~\ref{thm:lift}, every center-preserving witness descends to an ordinary operator on $W$. Evaluating witnesses at representatives of a single point or a pair then establishes the required local or $2$-local condition on $W$.
\end{proof}

\begin{corollary}\label{cor:interp-lift}
Given a center-preserving linear map $T$ on $V$, expressed as $T(x+tC)=A(x)+(\psi(x)+t\nu)C$, the map is local with center-preserving witnesses precisely when, for every $x\in W$ and $t\in\C$, there exist an ordinary operator $S$ on $W$ and a solution $(\ell,\mu)$ of \eqref{eq:lift} for $S$ satisfying
\[
S(x)=A(x),\qquad \ell(x)+t\mu=\psi(x)+t\nu.
\]
The linear $2$-local condition demands that these same equations hold simultaneously at the two prescribed points for a single choice of $S$, $\ell$, and $\mu$. For a possibly nonlinear map of the form $\widehat\Delta(x+tC)=A(x)+F(x,t)C$, the $2$-local condition with center-preserving witnesses is characterized by the identical two-point equations, substituting $F(x,t)$ for $\psi(x)+t\nu$.
\end{corollary}
\begin{proof}
These relations constitute the explicit interpolation constraints arising from the unique description of every center-preserving witness established in Theorem~\ref{thm:lift}.
\end{proof}

\begin{corollary}\label{cor:ranklift}
Every rank-one operator on $W$ satisfying one of the selected identities admits a center-annihilating lift to $V$. Specifically, given $S(x)=f(x)v$ on $W$, the map
\[
R(x+tC)=f(x)(v+aC)
\]
satisfies the same identity on $V$ for any $a\in\C$. Local and $2$-local maps on $W$ admitting rank-one or zero witnesses therefore lift to local and $2$-local maps on $V$ by retaining the same values on the vector-space copy of $W$ and ignoring the central coordinate.
\end{corollary}
\begin{proof}
For a rank-one operator $S$, the form $\theta_S$ vanishes, and $S(\beta_S)=0$ holds because the images of $S$ commute, which in turn implies $f(\beta_S)=0$. Setting $\ell=af$ and $\mu=0$ in \eqref{eq:lift} verifies the identity. The interpolation claim follows by utilizing the lifts with $a=0$ of the witnesses evaluated at the projected vectors.
\end{proof}
The nonlinear examples at weight zero constructed in Theorem~\ref{thm:nonlinearzero} lift directly. At nonzero weight, the sign projections utilized alongside evaluation operators in Theorem~\ref{thm:nonlinearnonzero} also admit center-annihilating lifts. Because their ranges contain only one sign of nonzero grades, $\theta_S=0$, and their lifts with zero central values follow from Theorem~\ref{thm:lift} by setting $(\ell,\mu)=(0,0)$.

\begin{example}
The requirement of center-preserving witnesses is essential for obtaining a well-defined quotient operator. At weight zero, for the anti-Rota--Baxter identity, the map given by $R(C)=L_0$ and $R(L_n)=0$ for all $n$ satisfies both identities according to Lemma~\ref{lem:rankone}. At nonzero weight, the assignment $R(C)=L_0$, $R(L_0)=0$, $R(L_n)=-\lambda L_n$ for $n>0$, and $R(L_n)=0$ for $n<0$ satisfies the Rota--Baxter identity via the mixed-sign profile described in Theorem~\ref{thm:virlambda}. Because neither operator preserves the center, the standard quotient formula remains undefined for both.
\end{example}

\subsection{A minimal-rank linear two-local counterexample}

A construction made possible by the nontrivial center of the Virasoro algebra is now established, operating without the use of homogeneous witnesses.

\begin{theorem}\label{thm:ranktwo-criterion}
For a Lie algebra $\mathfrak a$ and its one-dimensional central extension $\widehat{\mathfrak a} =\mathfrak a\oplus\C C$, consider a nonzero element $v\in\mathfrak a$. Setting $D=\ad_{\mathfrak a}v$ and $M=\operatorname{im}D+\ker D$, the condition $\dim(\mathfrak a/M)\ge2$ is assumed. Given independent functionals $f,\psi\in\operatorname{Ann}(M)$ and a linear functional $g$ on $\mathfrak a$ satisfying $g\circ D=\psi$, the map
\[
T(x+tC)=f(x)v+g(x)C
\]
is a linear $2$-local weight-zero Rota--Baxter map and a linear $2$-local anti-Rota--Baxter map on $\widehat{\mathfrak a}$, for both identities with center-annihilating witnesses. It has rank two and satisfies neither ordinary identity.
\end{theorem}
\begin{proof}
The vanishing of $\psi$ on $\ker D$ ensures that prescribing $g(Dx)=\psi(x)$ on $\operatorname{im}D$ is consistent, allowing this prescription to be extended linearly. Because $fD=0$ while $gD=\psi\ne0$, the functionals $f$ and $g$ are independent, which establishes that the map has rank two. The outputs of $T$ commute, yielding the defect
\begin{equation}\label{eq:ranktwo-defect}
T(B_T(x,y))=(f(x)\psi(y)-f(y)\psi(x))C.
\end{equation}
Only the component in $\mathfrak a$ of the inner bracket is relevant here, as $T(C)=0$. The right side evaluates to a nonzero value for certain pairs due to the independence of $f$ and $\psi$, causing both identities to fail.

The prescribed pair of values can always be interpolated by an ordinary operator annihilating $C$. For linear functionals $h,k$ on $\mathfrak a$, the operator
\[
R(x+tC)=h(x)v+k(x)C
\]
satisfies both identities provided $hD=0$ and $kD$ is a scalar multiple of $h$. The bracket of its outputs vanishes, and a computation analogous to \eqref{eq:ranktwo-defect} reveals that $R(B_R(x,y))=0$. It therefore suffices to interpolate the two prescribed vectors $x$ and $y$ after projection to $\mathfrak a$.

When $f(x)=f(y)=0$, the operator $R(z+tC)=g(z)C$ serves as a valid witness, satisfying both identities since its image is central. Otherwise, the roles of $x$ and $y$ may be interchanged if necessary to ensure $f(x)\ne0$. If the classes of $x$ and $y$ in $\mathfrak a/\operatorname{im}D$ are independent, setting $h=f$ and selecting $k$ on this quotient to take the values $g(x)$ and $g(y)$ yields $kD=0$.

In the remaining case, $y=cx+Dz$ for some $c\in\C$ and $z\in\mathfrak a$. Should $g(Dz)=0$, setting $h=f$ and choosing $k$ on the quotient such that $k(x)=g(x)$ results in $k(y)=c g(x)=g(y)$. If $g(Dz)\ne0$, then $\psi(z)\ne0$, meaning $z$ possesses a nonzero class in $\mathfrak a/M$. The class of $x$ is similarly nonzero. A functional $h$ on $\mathfrak a/M$ can then be selected such that $h(x)=f(x)$ and $h(z)\ne0$. This functional exists by prescribing its values on the two classes if they are independent; if they are dependent, the first condition already guarantees the second is nonzero. This ensures $h(y)=c f(x)=f(y)$ and confirms that $h$ vanishes on $M$. Setting $\tau=\psi(z)/h(z)$ and prescribing $k(Du)=\tau h(u)$ on $\operatorname{im}D$ is well-defined, as $h$ annihilates $\ker D$. Extending $k$ to satisfy $k(x)=g(x)$, which is possible since $x\notin\operatorname{im}D$, yields $k(y)=c g(x)+\tau h(z)=g(y)$. The resulting operator $R$ satisfies $hD=0$ and $kD=\tau h$, successfully interpolating both vectors and exhausting all cases.
\end{proof}

\begin{theorem}\label{thm:vir-ranktwo}
On the Virasoro algebra, the minimal rank of a proper linear
$2$-local weight-zero Rota--Baxter map is two. The identical lower bound
holds for the anti-Rota--Baxter identity, with a single construction
satisfying both assertions.
\end{theorem}
\begin{proof}
Applying Theorem~\ref{thm:ranktwo-criterion} to
$\mathfrak a=W$ and $v=L_0+L_2$ yields the adjoint action in $W$:
\[
D(L_n)=-nL_n+(2-n)L_{n+2}.
\]
The kernel of $D$ is exactly $\C v$. Within the Laurent vector-field
realization, the commutation of two nonzero vector fields
$F(z)\partial_z$ and $G(z)\partial_z$ implies $(G/F)'=0$,
forcing them to be proportional.

A functional $f$ is specified by
\[
f(L_{2r})=
\begin{cases}
(-1)^r(r-1),&r\ge2,\\
0,&r\le1,
\end{cases}
\qquad f(L_{2r+1})=0.
\]
The functional $\psi$ vanishes at all even indices, while its values at odd
indices are determined by
\[
\psi(L_1)=1,\qquad
(2-n)\psi(L_{n+2})=n\psi(L_n)\quad(n\text{ odd}).
\]
This odd recurrence propagates in both directions, as $n$ and
$2-n$ remain nonzero. Direct substitution confirms that $fD=\psi D=0$.
Both functionals additionally vanish at $v$, ensuring they annihilate
$\operatorname{im}D+\ker D$. Independence follows from the evaluations
$f(L_4)=1$, $\psi(L_4)=0$, $f(L_1)=0$, and $\psi(L_1)=1$,
verifying the required dimension hypothesis.

An explicit functional $g$ is obtained by setting $g(L_{2r})=0$ for every
integer $r$ and $g(L_1)=0$, alongside the recurrence
\[
(2-n)g(L_{n+2})-ng(L_n)=\psi(L_n)\quad(n\text{ odd}).
\]
This construction yields $gD=\psi$ and, specifically, $g(L_3)=1$.
The resulting operator $T$ from Theorem~\ref{thm:ranktwo-criterion}
satisfies $T(L_4)=v$, $T(L_1)=0$, $T(L_3)=C$, and $T(C)=0$.
Evaluating the pair $(L_4,L_1)$ in $V$ produces
\begin{align*}
[T(L_4),T(L_1)]&=[v,0]=0,\\
T\bigl([T(L_4),L_1]+[L_4,T(L_1)]\bigr)
&=T([L_0+L_2,L_1])\\
&=T(-L_1+L_3)=C\ne0.
\end{align*}
This computation explicitly exhibits the defect recorded in \eqref{eq:ranktwo-defect},
confirming that neither ordinary identity holds.
The $2$-local property for both identities, utilizing
center-annihilating witnesses, is inherited directly from
Theorem~\ref{thm:ranktwo-criterion}. The independent output
vectors $T(L_4)=v$ and $T(L_3)=C$ span the image of $T$,
establishing $T$ as a proper linear $2$-local map of rank two for both
identities. Theorem~\ref{thm:lineartwo-rankone} precludes ranks zero
and one, which establishes minimality.
\end{proof}

\begin{remark}
The operator constructed in Theorem~\ref{thm:vir-ranktwo} descends to the
ordinary rank-one operator $x\mapsto f(x)v$ on $W$, since $fD=0$.
Its central component introduces the nonzero defect
\eqref{eq:ranktwo-defect}. Even within the restricted class of linear maps
possessing center-annihilating witnesses, an ordinary quotient operator
fails to guarantee that the original $2$-local map is itself ordinary.
\end{remark}\subsection{A restriction on higher-rank linear two-local maps}

A necessary condition applicable to arbitrary witnesses is established below, providing a useful constraint for further classification at weight zero and for the anti-Rota--Baxter identity.

\begin{proposition}\label{prop:nilpotent}
Given a linear $2$-local map $T$ for either of these identities
on a Lie algebra $\mathfrak g$, with $I=\operatorname{im}T$, the linear endomorphism
\[
A_u\colon I\longrightarrow I,\qquad A_u(v)=T([v,u])
\]
has no nonzero eigenvalue for each $u\in\ker T$. In particular, if $I$ is
finite-dimensional, all the operators $A_u$ are nilpotent.
\end{proposition}
\begin{proof}
Suppose $A_u(v)=a v$ for some $a\ne0$ and $v\ne0$. Setting $w=[v,u]$, any witness at $(u,w)$ satisfies $R(u)=0$ and $R(w)=a v$. The inner expression $B_R(u,w)$ then evaluates to $-a w$, whose image under $R$ is $-a^2v\ne0$. Because the bracket of the outputs $R(u)$ and $R(w)$ vanishes, this contradicts the selected identity.
\end{proof}

\begin{corollary}
For a rank-two linear $2$-local map $T$ satisfying the
hypotheses of Proposition~\ref{prop:nilpotent}, either $T([\operatorname{im}T,\ker T])=0$,
or there exists a one-dimensional subspace $J$ of $\operatorname{im}T$
such that
\[
T([\operatorname{im}T,\ker T])\subseteq J,\qquad
T([J,\ker T])=0.
\]
\end{corollary}
\begin{proof}
According to Proposition~\ref{prop:nilpotent}, the operators $A_u$
constitute a linear subspace of nilpotent endomorphisms of a
two-dimensional space. When some $A_u$ is nonzero, it can be represented in the form
$\left(\begin{smallmatrix}0&1\\0&0\end{smallmatrix}\right)$.
Any other operator $A_{u'}$ in this subspace is traceless and has determinant zero.
The determinant of $A_{u'}+t A_u$ must vanish for all $t\in\C$; examining the coefficient of $t$ forces the lower-left entry
of $A_{u'}$ to vanish. Its diagonal entries are consequently zero. Every $A_{u'}$ is therefore a scalar multiple of $A_u$, meaning they share a common image and kernel line $J$, which yields the stated conclusion.
\end{proof}
\section{Concluding Remarks and Open Problems}

Theorems~\ref{thm:lineartwo-rankone} and \ref{thm:vir-ranktwo} establish the minimal rank of a proper linear $2$-local map on $V$ at weight zero and for the anti-Rota--Baxter identity. Because this construction utilizes center-annihilating witnesses and descends to an ordinary quotient operator on $W$, it sharply distinguishes the two-point interpolation problem on a central extension from that on its underlying quotient algebra.

At nonzero weight, Theorem~\ref{thm:unrestricted-lzero-nonzero} resolves the linear $2$-local problem for maps with image in $\C L_0$. While Proposition~\ref{prop:rankone-idempotent} provides necessary conditions for arbitrary image lines and Theorem~\ref{thm:all-rank-one-witnesses} gives a complete classification under the restriction to rank-one witnesses, the general case remains partially open. Specifically, it is yet to be determined whether the arbitrary-image rank-one setting with unrestricted witnesses exhibits rigidity at nonzero weight.

Several broader classification problems remain open, including the unrestricted classification of higher-rank linear $2$-local maps on $W$ and the fully unrestricted linear problem on $V$ at nonzero weight. Proposition~\ref{prop:nilpotent} supplies a necessary kernel condition that may facilitate further progress at weight zero and for the anti-Rota--Baxter identity. Additionally, characterizing all local and $2$-local maps tested against homogeneous witnesses of varying nonzero degree presents a natural direction for future work when the linearity hypothesis of Theorem~\ref{thm:linear-homogeneous} is dropped.

\section*{Declarations}
\subsection*{Acknowledgments}
 S. Asif is supported by the High-level Talent Research Start-up Project Funding of Henan Academy of Sciences ( No. 241819105).
 \subsection*{Data availability} No datasets were generated or analyzed during the current study.
\subsection*{Author contribution} All the authors contributed equally to this work.
\subsection*{Conflict of interest/Competing interests}The authors declare that they have no conflict of interest and competing interests.

\end{document}